\documentclass[11pt,a4paper]{article}

\usepackage[utf8]{inputenc}
\usepackage[T1, T2A]{fontenc}
\usepackage[english]{babel}

\usepackage{graphicx}
\usepackage{float}

\usepackage{csquotes}

\usepackage{amsmath}
\usepackage{amssymb}
\usepackage{amsthm}

\theoremstyle{plain}
\newtheorem{theorem}{Theorem}
\newtheorem{lemma}{Lemma}
\newtheorem{corollary}{Corollary}

\theoremstyle{definition}
\newtheorem{definition}{Definition}
\newtheorem{remark}{Remark}

\newtheorem*{reform}{Reformulation of Theorem~\ref{th:HU}}
\newtheorem*{questionHU}{Hirasawa--Uchida Problem}

\usepackage[top=30mm, bottom=30mm, left=35mm, right=35mm]{geometry}
\usepackage{microtype}

\usepackage{titlesec}
\titleformat{\section}
  {\normalfont\large\bfseries\filcenter} %
  {\thesection.}                                 %
  {0.5em}                                         %
  {}                                            %

\usepackage[
    backend=biber,
    style=numeric,
    sorting=nty,
    giveninits=true,
    maxnames=99,
    minnames=1
]{biblatex}

\DeclareNameAlias{author}{given-family}
\DeclareNameAlias{editor}{given-family}

\DeclareFieldFormat[article,book,incollection,inproceedings,unpublished]{title}{\mkbibemph{#1}}
\DeclareFieldFormat[article,book,incollection,inproceedings,unpublished]{journaltitle}{#1}

\DeclareFieldFormat[article]{volume}{\textbf{#1}}

\DeclareFieldFormat[article]{number}{No.~#1}

\renewbibmacro*{volume+number+eid}{%
  \printfield{volume}%
  \setunit{\addspace}%
  \printfield{number}%
  \setunit{\addcomma\space}%
  \printfield{eid}}

\renewbibmacro{in:}{%
  \ifentrytype{article}{}{\printtext{\bibstring{in}\intitleunit}}}

\usepackage{booktabs}
\usepackage{tabularx}

\usepackage[hidelinks]{hyperref}

\title{\vspace{0cm}\Large\bfseries THE GORDIAN COMPLEX IS AN $\mathbb{R}^\infty$-MANIFOLD}

\author{\small\textsc{ALEXEY YU. MILLER}}

\date{\small\itshape }

\usepackage{epigraph}
\begin{document}

\maketitle

\begin{abstract}
We prove that in the Gordian graph, for any $n \ge 2$ and any star subgraph on $n + 1$ vertices, there exists an infinite clique whose vertices are all adjacent to every vertex of the given star subgraph. This implies that every simplex in the Gordian complex is a face of simplices of arbitrarily high dimension, thereby resolving the Hirasawa--Uchida problem. 
As a consequence, we conclude that the geometric realization of the Gordian complex is an $\mathbb{R}^\infty$-manifold.
\end{abstract}

\epigraph{If there are ``strange objects'', there must also be ``strange facts''.}{--- V. Rudnev}
\section{Introduction}

The \emph{Gordian distance} $d_G(K, Q)$ between two unoriented tame knots $K$ and $Q$ is defined as the minimal number of crossing changes required to transform $K$ into~$Q$, where the minimum is taken over all diagrams. The \emph{Gordian complex} $\mathcal{G}$ is a simplicial complex whose vertices are isotopy classes of tame knots in $S^3$, and a set of $n+1$ vertices spans an $n$-simplex if and only if the corresponding knots have pairwise Gordian distance one. The $1$-skeleton of~$\mathcal{G}$ is called the \emph{Gordian graph}.
In 2002, M.~Hirasawa and Y.~Uchida~\cite{HU02} introduced the Gordian complex and showed that for every edge in~$\mathcal{G}$, there exists a simplex of arbitrarily high dimension containing~it. They also posed the following  problem~\cite[Problem~2]{HU02}.

\begin{questionHU}
   \emph{Let $\sigma$ be an $n$-simplex of $\mathcal{G}$ ($n \ge 2$). Then does $\mathcal{G}$ have an arbitrarily high dimensional simplex which contains~$\sigma$ as a subcomplex?}
\end{questionHU}

Over the next two decades, this problem attracted considerable attention, giving rise to a number of related results. Analogous questions have been extensively studied for complexes associated with classical moves other than crossing changes. In~particular, the $n=0$ analogue of the Hirasawa--Uchida problem has been resolved affirmatively for various moves in both the classical and virtual knot settings, as summarized in Table~\ref{tab:1}.
By contrast, M. Okada~\cite{okadaDeltaunknottingOperationSecond1990} and H.~Murakami~\cite{Murakami1985} proved that the complexes of classical knots associated with the~\mbox{$\Delta$-move} and the $\#$-move, respectively, contain no simplices of dimension greater than one.

A closely related paper by S. Baader~\cite{Ba06} also played an important role in subsequent developments. The main result of~\cite{Ba06} states that for every pair of knots $K$ and $Q$ at Gordian distance two, there exist infinitely many non-equivalent knots at Gordian distance one from both $K$ and $Q$. 
Together with the result of Hirasawa and Uchida, this implies that in the Gordian graph, for every star subgraph on three vertices there exist infinitely many vertices adjacent to both leaves of the star. Such a perspective highlights the connection between this result and the Hirasawa--Uchida problem. Furthermore, this result has inspired various generalizations and analogues involving other local moves (see~\cite{Ho08, horiuchiIntersectionTwoSpheres2014, Ho12}).
\begin{table}[H]
  
\centering
\small
\renewcommand{\arraystretch}{1.35}
\begin{tabularx}{\textwidth}{c X X c}
\toprule
\textbf{Year} & \textbf{Move} & \textbf{Authors} & \textbf{Paper} \\
\midrule
2006 & $C_k$-move with $k\ge 3$ & Y. Ohyama & \cite{O06} \\
2009 & Pass-move & Y. Nakanishi, Y. Ohyama & \cite{NO09} \\
2017 & $H(m)$-move with $m\ge 2$ & K. Zhang, Z. Yang, F. Lei & \cite{ZYL17} \\
2018 & $\overline{\#}$-move & K. Zhang, Z. Yang & \cite{ZY18} \\
2019 & $k$-move with even $k\ge 2$ & K. Zhang, Z. Yang & \cite{ZY19} \\
2020 & Region crossing changes & A. Gill, M. Prabhakar, A. Vesnin & \cite{GPV20} \\
2023 & 4-move & D. Ali, Z. Yang, A. Hussain, M. Ali  & \cite{AYHA23}  \\
\midrule
2012 & $v$-move & S.\;Horiuchi,\;K.\;Komura, Y.~Ohyama, M. Shimozawa & \cite{HKOS12} \\
2013 & Forbidden moves & S. Horiuchi, Y. Ohyama & \cite{HO13} \\
2020 & Arc shift move & A. Gill, M. Prabhakar, A. Vesnin & \cite{GPV20} \\
\bottomrule
\end{tabularx}
\caption{ The $n=0$ analogue of the Hirasawa--Uchida problem for classical and virtual knots.}
\label{tab:1}
\end{table}

The main result of the present paper combines and generalizes the results of Hirasawa--Uchida and Baader and can be stated as follows.

\begin{theorem}\label{th:HU}
In the Gordian graph, for any $n \ge 2$ and any star subgraph on $n + 1$ vertices, there exists an infinite clique whose vertices are all adjacent to every vertex of the given star subgraph.
\end{theorem}

The proof of Theorem~\ref{th:HU}  consists of two steps. First, we construct a family of candidate knots to serve as vertices of the desired clique. Second, we show that this family is infinite. The first step involves a series of diagrammatic constructions  that admit a natural interpretation in the framework of Goussarov--Habiro clasper theory.  The second step relies on two ingredients: a criterion for determining whether one knot is a companion of another, based on the non-splittability of an associated two-component link, and repeated applications of Malyutin's Tomsk Lemma~\cite[Lemma~2]{MillerMalyutinAlekseev2025}.

Theorem~\ref{th:HU}  immediately yields an affirmative answer to the Hirasawa--Uchida problem.

\begin{corollary}\label{cor:question}
Every simplex in the Gordian complex $\mathcal{G}$ is a face of simplices of arbitrarily high dimension.
\end{corollary}

Moreover, Theorem~\ref{th:HU} sheds light on the local topology of the Gordian complex~$\mathcal{G}$. Combining this theorem with standard techniques from~\cite{Sakai2020}, we obtain the following result.

\begin{corollary}\label{cor:infty}
  The geometric realization of the Gordian complex $\mathcal{G}$ is an~\mbox{$\mathbb{R}^\infty$-ma}nifold.
\end{corollary}

\subsubsection*{AI use statement}
The author used AI solely for text editing. All mathematical proofs and figures were produced entirely by the author. The author assumes full responsibility for the final manuscript.

\subsubsection*{Remark} The main result of the present paper substantially generalizes an earlier partial result obtained by Malyutin, Alekseev, and the author in~\cite{MillerMalyutinAlekseev2025}. The main result of the present paper was announced in the short note~\cite{Miller2026} to meet the requirements for the author's PhD thesis defense.

\subsubsection*{Organization of the paper}

In \textbf{Section~\ref{sec:pre}}, we present three auxiliary lemmas. Lemma~\ref{lem:torus-meridian} serves to verify the incompressibility of tori in knot complements. Malyutin's Tomsk Lemma (Lemma~\ref{lem:tomsk}) serves to verify the non-splittability of two-component links of a special form. Lemma~\ref{lem:spec-diag} describes a specific diagrammatic relationship between knots corresponding to the vertices of a star subgraph of the Gordian graph. We prove this lemma in the same section. 
The proofs of Lemmas~\ref{lem:torus-meridian} and~\ref{lem:tomsk} rely on standard techniques and can be found in detail in~\cite{MillerMalyutinAlekseev2025}.
In \textbf{Section~\ref{sec:main}}, we reformulate Theorem~\ref{th:HU} and prove~it.
In~\textbf{Section~\ref{sec:GH}}, we provide a remark on the construction used in the proof of Theorem~\ref{th:HU}. Finally, in~\textbf{Section~\ref{sec:cor}}, we prove Corollaries~\ref{cor:question} and~\ref{cor:infty}.

\subsubsection*{Acknowledgments}
The author is grateful to his advisor, Andrei V. Malyutin, for valuable geometric insights, a remarkably useful lemma, and steadfast support.  The author expresses his gratitude to Ilya Alekseev for in-depth discussions and thoughtful analysis regarding the results in Section~\ref{sec:pre}. The author would like to thank Semёn Podkorytov for pointing out the connection with infinite-dimensional manifolds. The author is indebted  to Vasily Ionin for carefully reading the entire draft and offering constructive comments. Finally, the author  wishes to thank Simona Kurapova for fruitful discussions and for carefully reviewing the figures.

\newpage
\section{Preliminaries}\label{sec:pre}

\begin{definition}
  A knot $K^*$ is a \emph{satellite} of a nontrivial knot $K$ if there exist a simple closed curve $q$ lying in some solid torus $V$, not contained in \mbox{any~$3$-ball} inside~$V$, and not isotopic to the core $c$ of $V$, and an embedding~$\varphi \colon V \to S^3$ such that the simple closed curve $\varphi(c) \subset S^3$ represents the ambient isotopy class of $K$, and the simple closed curve~$\varphi(q) \subset S^3$ represents the ambient isotopy class of~$K^*$. If $K^*$ is a satellite of~$K$, then~$K$ is called a \emph{companion} of $K^*$.
\end{definition}

\begin{remark}{\label{rem:inco-companion}} 
Let $k$ be a simple closed curve in $S^3$ representing the ambient isotopy class of the knot $K$, let $N(k)$ be a closed tubular neighborhood of $k$, and let $T$ be an incompressible non-boundary-parallel torus in~\mbox{$S^3 \setminus \operatorname{Int}\big(N(k)\big)$}. Suppose there exists an embedding $\varphi \colon V \to S^3$ of some solid torus $V$ into $S^3$ such that~$\varphi(\partial V) = T$ and the simple closed curve~$\varphi(c) \subset S^3$, where $c$ is the core of~$V$, represents the ambient isotopy class of a nontrivial knot $Q$. In this case, $Q$ is a~companion of $K$.

\end{remark}

Recall that an essential simple closed curve in the torus $\partial (D^2 \times S^1)$ is called a~\emph{meridian curve} if it bounds a disk in the solid torus \(D^2 \times S^1\). For a link $K\cup L$ in $S^3$, we say $K$ is \emph{unlinked to $L$} if there exists a 2-sphere in~$S^3\setminus (K\cup L)$ that separates~$K$ and~$L$, and otherwise $K$ is \emph{linked to~$L$}.

\begin{lemma}[see~\cite{MillerMalyutinAlekseev2025}]\label{lem:torus-meridian}
Let $W$ be a nontrivially knotted solid torus in $S^3$, and let~$K$ be a knot in $\operatorname{Int}(W)$. Then the following conditions are equivalent\/{\rm:}
\begin{enumerate}
\item[$(1)$] a meridian  
 curve of the solid torus $W$ is linked 
 to $K$\/{\rm;}
\item[$(2)$] the torus $\partial W$ is incompressible in $S^3 \setminus K$.
\end{enumerate}
\end{lemma}

\begin{definition}
We say that a surface $H \subset S^3$ is an \emph{unknotted torus with a hole} {\rm(}\/or \emph{unknotted one-holed torus}\/{\rm)} if there exists an unknotted solid torus~$V \subset S^3$ such that~$H \subset \partial V$ and $\partial V \setminus H$ is an open disk.  
\end{definition}

A pair of simple closed curves lying in an unknotted one-holed torus \(H\) is called a \emph{meridian-longitude pair} of \(H\) if it is a meridian-longitude pair of some unknotted torus that contains \(H\).

\begin{lemma}[Malyutin, \cite{MillerMalyutinAlekseev2025}]\label{lem:tomsk}
Let $K$ be a knot in $S^3$, let $H$ be an unknotted one-holed torus in~$S^3 \setminus K$, and let $\{m_H,l_H\}$ be a meridian-longitude pair of~$H$. 
If each of $m_H$ and~$l_H$ is linked to $K$, then~$\partial H$ is linked to $K$.
\end{lemma}

\begin{figure}[H]
\centering{\includegraphics[width=0.9\linewidth]{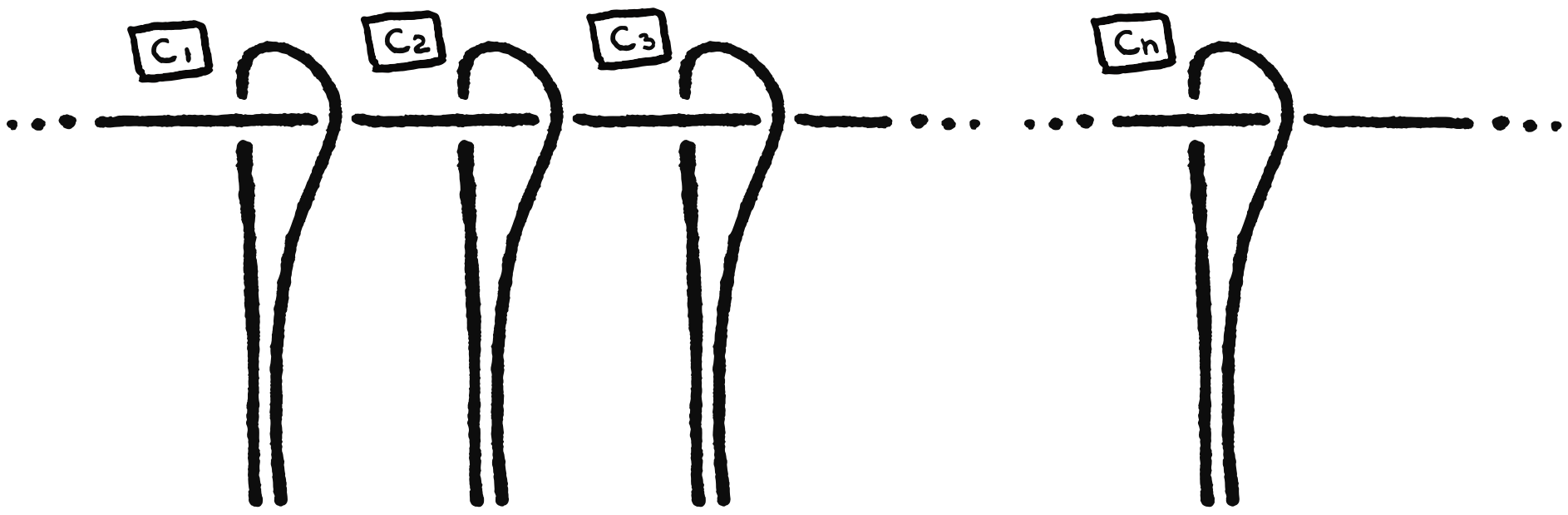}}
\caption{
  Local structure of a special diagram of $K_0$.
}
\label{ris:specdiag}
\end{figure}

\begin{lemma}\label{lem:spec-diag}
 Let $n \ge 2$ and let $K_0, K_1, \dots, K_n$ be pairwise non-isotopic knots such that~$K_i$ differs from $K_0$ by a single crossing change for each $i\in \{1,2,\dots, n\}$. 
 Then~$K_0$ admits a \emph{special diagram} locally structured as shown in Fig.~\ref{ris:specdiag} and such that changing the crossing labeled $\boxed{c_i}$ in this diagram yields a diagram of $K_i$ for each $i\in \{1,2,\dots, n\}$.
\end{lemma}

\begin{proof}[Proof of Lemma~\ref{lem:spec-diag}]
We begin the proof by introducing an auxiliary knot transformation, referred to as \emph{band sliding}.
\begin{figure}[H]
\center{\includegraphics[width=0.95\linewidth]{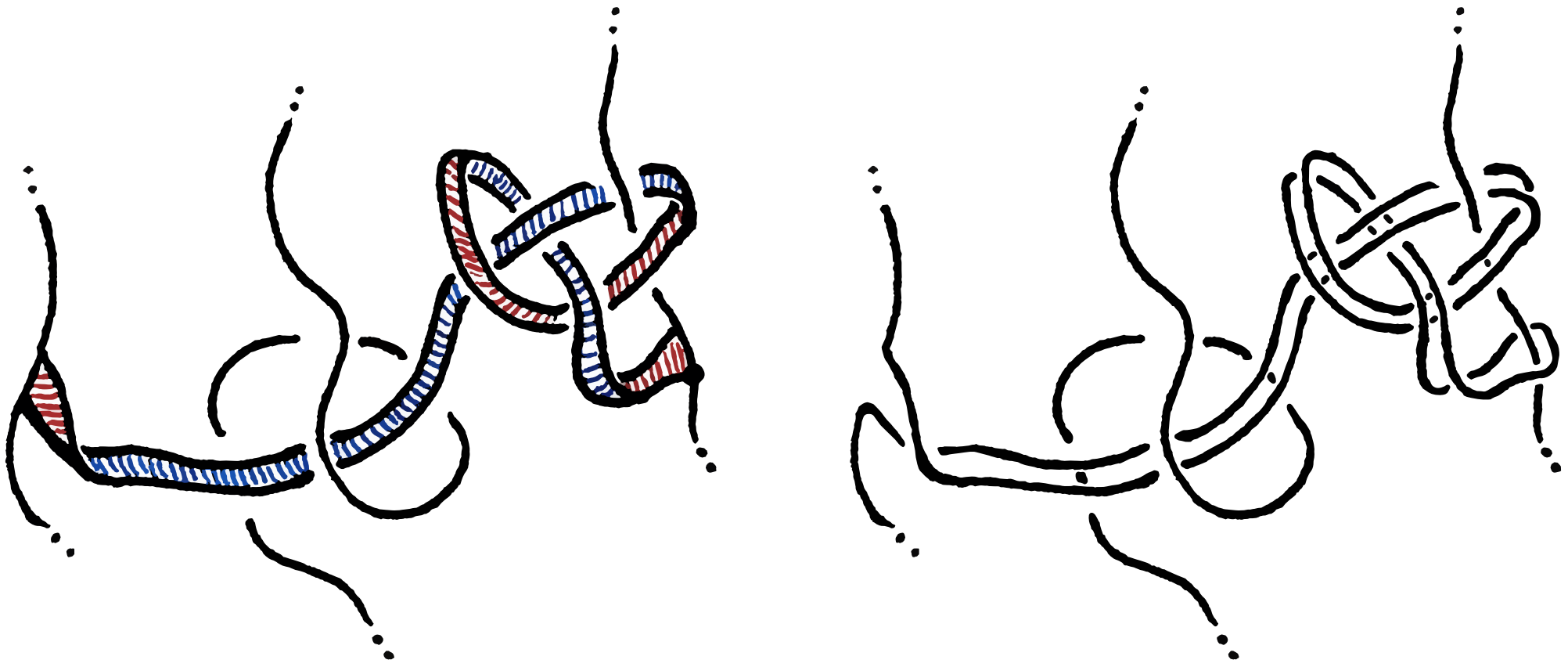}}
\caption{Band sliding.}
\label{ris:band-slide}
\end{figure}
Let $K$ be a knot in $S^3$, and let $I$ be the unit interval $[0,1]$. Let $b\colon I\times I\to S^3$ be an embedding of the square into the $3$-sphere such that $b(I\times I) \cap K = b(I \times \partial I)$. We color one side of the resulting band $b(I\times I)$ red and mark one of its corners with a black dot (see Fig.~\ref{ris:band-slide}). The knot obtained from $K$ by the operation shown in Fig.~\ref{ris:band-slide} is called the result of \emph{band sliding} along the colored band $b(I\times I)$ with a marked corner.
\begin{figure}[H]
\center{\includegraphics[width=0.8\linewidth]{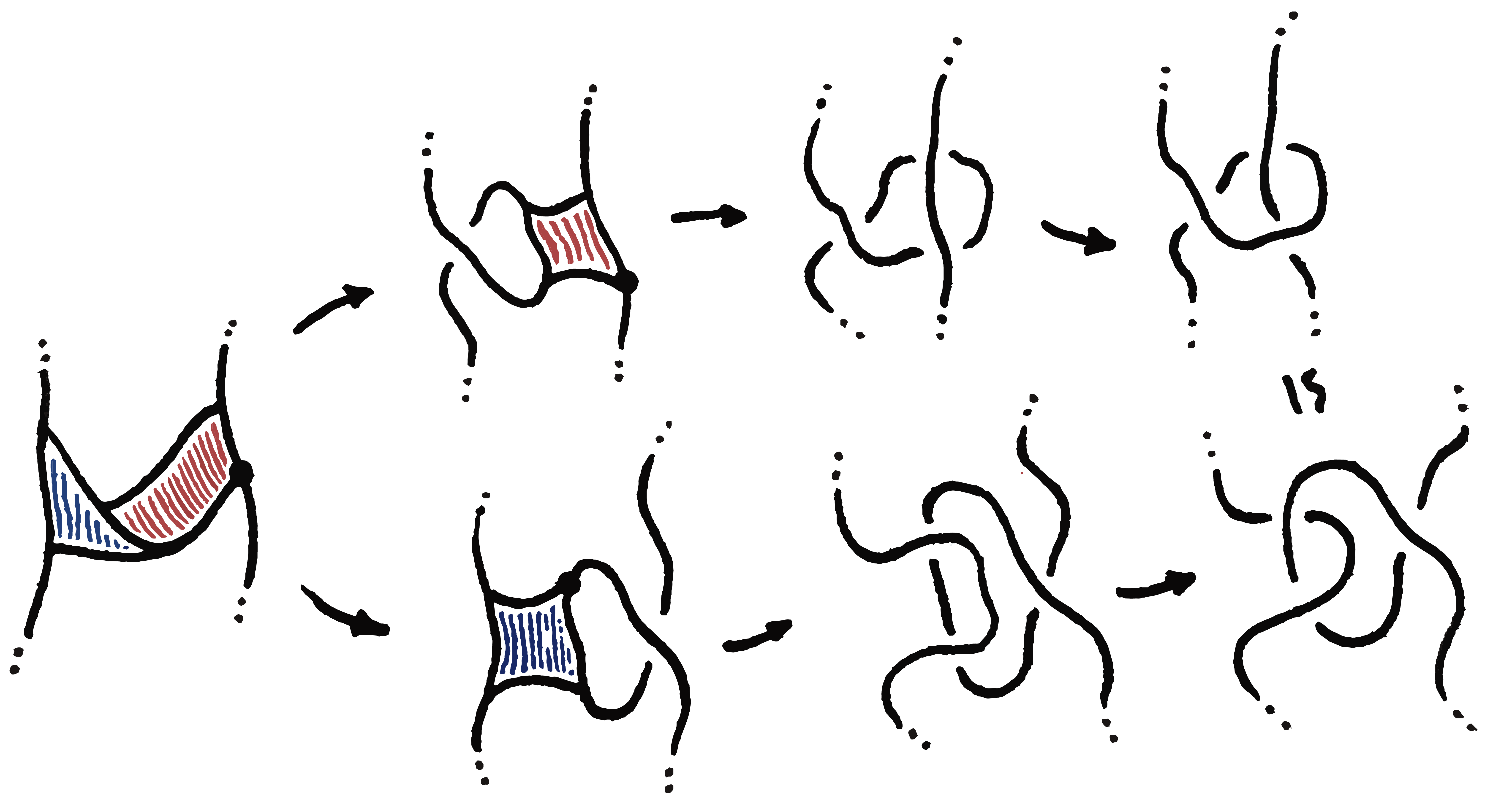}}
\caption{Examples of band sliding.}
\label{ris:band-slide-exam}
\end{figure}
This operation is performed by displacing one boundary edge of the band $b(I\times I)$ away from the red side and subsequently changing the crossing that arises near the marked corner, as illustrated in Fig.~\ref{ris:band-slide-exam}.

As shown in Fig.~\ref{ris:criteria-band}, two knots are related by a single crossing change if and only if they differ by a single band sliding. We apply this equivalent criterion to investigate the mutual relationships among the knots $K_0, K_1, \dots, K_n$.

Let $k_0$ be a simple closed curve in $S^3$ that represents the knot $K_0$. Since each of the knots $K_1, K_2, \dots, K_n$ differs from $K_0$ by a single crossing change, there exist embedded colored bands with marked corners $B_1, B_2, \dots, B_n \subset S^3$ such that, for each~\mbox{$i \in \{1, 2, \dots, n\}$}, band sliding along $B_i$ turns the curve $k_0$ into a curve $k_i$ representing~$K_i$. For each $i \in \{1, 2, \dots, n\}$, the intersection $B_i \cap k_0$ consists of two arcs. We refer to the arc containing the marked corner as the \emph{head} of $B_i$, and the remaining arc is called its \emph{tail}.

\begin{figure}[H]
\center{\includegraphics[width=1\linewidth]{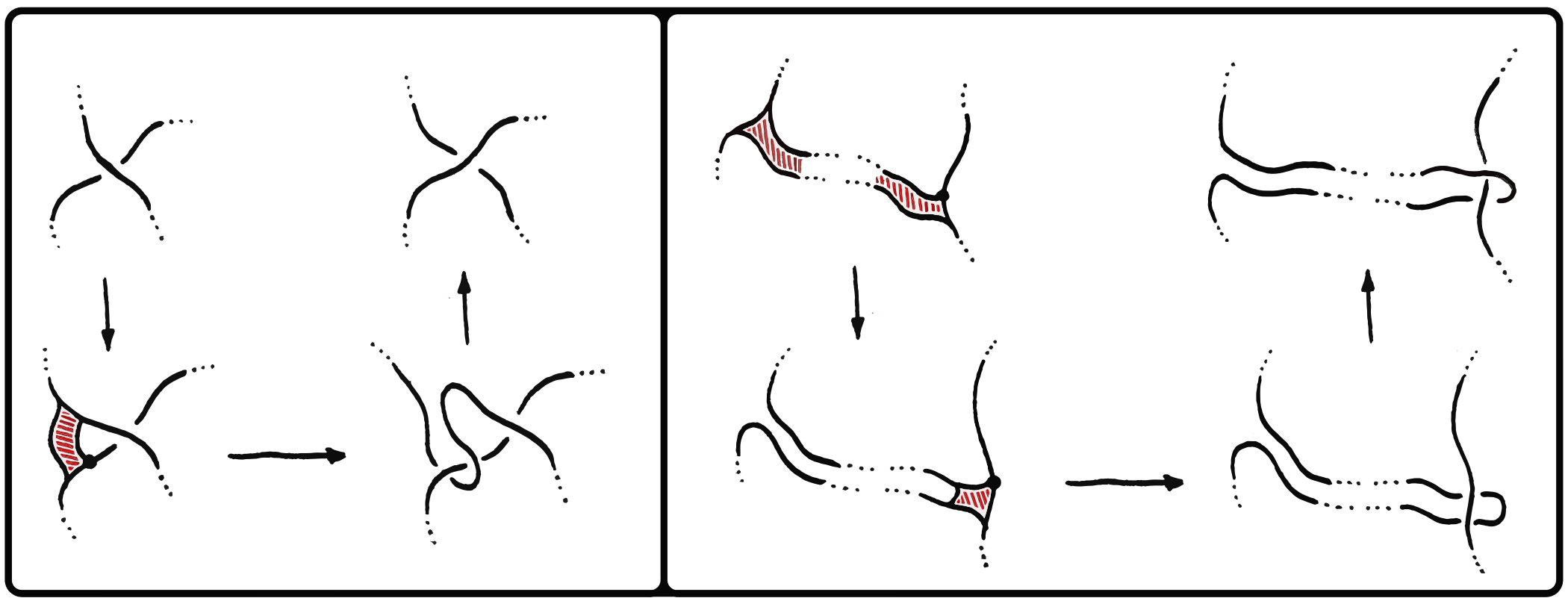}}
\caption{A band sliding is equivalent to a crossing change.}
\label{ris:criteria-band}
\end{figure}

\begin{figure}[H]
\center{\includegraphics[width=0.8\linewidth]{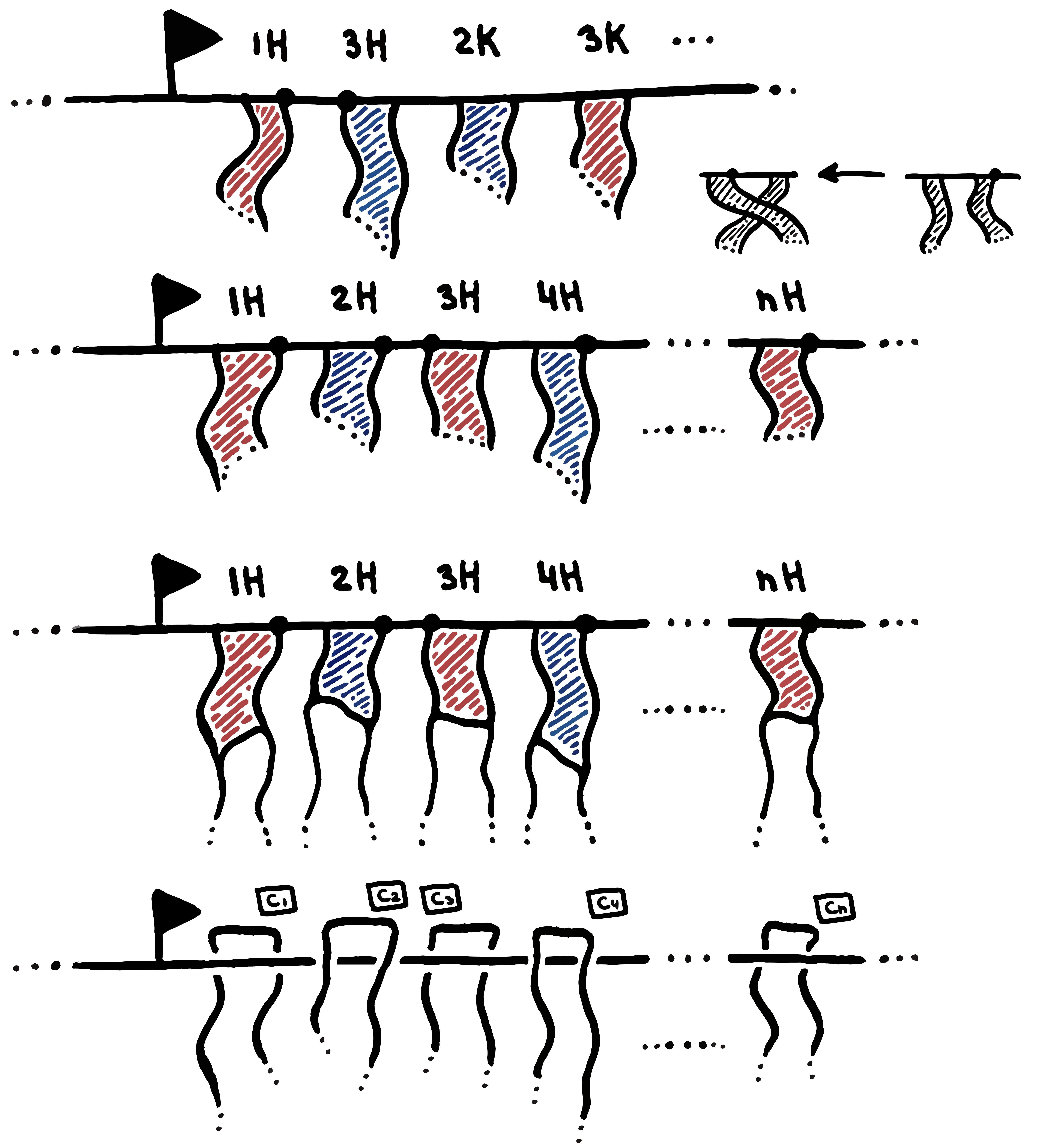}}
\caption{Sliding the heads along the curve and further elementary isotopies.}
\label{ris:bandsbands}
\end{figure}
By sliding the head of each band along $k_0$ within a small tubular neighborhood of~$k_0$ while keeping its tail fixed --- and ensuring the head never passes through its own tail --- the collection of bands $B_1, B_2, \dots, B_n$ can be arranged  such that  their heads are ordered numerically along a small arc of $k_0$ (see Fig.~\ref{ris:bandsbands}). Since this repositioning is achieved via an isotopy of the bands, the ambient isotopy class of the result of each band sliding remains unchanged.
If any mutual intersections among the bands remain after the isotopy, they can be eliminated by choosing the bands to be sufficiently narrow and applying a standard general position argument. The remaining elementary isotopies required to construct the desired special diagram of the knot $K_0$ are shown in Fig.~\ref{ris:bandsbands} and Fig.~\ref{ris:plat}.
\begin{figure}[H]
\center{\includegraphics[width=0.8\linewidth]{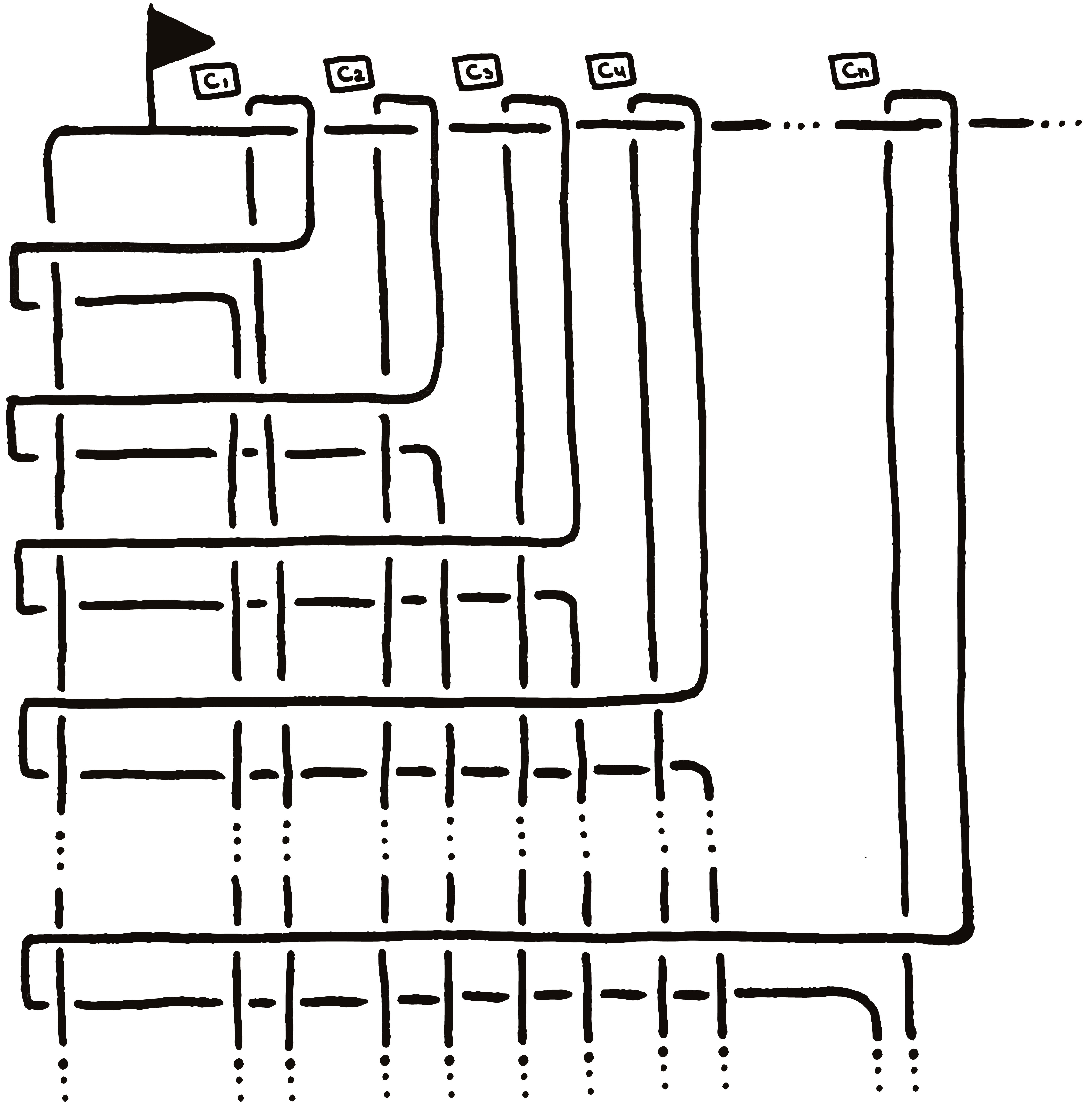}}
\caption{The diagram resulting from the series of final isotopies.}
\label{ris:plat}
\end{figure}
\end{proof}

\newpage
\section{Proof of the main theorem}\label{sec:main}
By expressing graph-theoretic notions such as  ``star subgraphs'', ``infinite cliques'', and~``adjacent vertices'' in terms of crossing changes, we obtain an equivalent, more explicit formulation of Theorem~\ref{th:HU}. We use this formulation and the associated notation throughout the proof.

\medskip
\medskip
\begin{reform}
  Let $n \ge 2$ and let $K_0, K_1, \dots, K_n$ be pairwise non-isotopic knots such that~$K_i$ differs from $K_0$ by a single crossing change for each~\mbox{$i\in \{1,2,\dots, n\}$}. Then there exists an infinite family of pairwise non-isotopic knots $\{J_m\}_{m=1}^\infty$ containing no knots ambiently isotopic to $K_0, K_1,\dots, K_n$ and satisfying the following properties:
\begin{enumerate}
\item[(1)] for any $k, m \ge 1$ with $k \neq m$, the knot $J_k$ differs from $J_m$ by a single crossing change;
\item[(2)] for any $i \in \{0, 1, \dots, n\}$ and any $m \ge 1$, the knot $K_i$ differs from $J_m$ by a single crossing change.
\end{enumerate}

\end{reform}

\medskip
\medskip
\noindent The proof of Theorem~\ref{th:HU}  proceeds in three steps:

\begin{itemize}
\item[$\circ$] We combine Lemma~\ref{lem:spec-diag} with Schubert's theorem on the finiteness of the number of companions to obtain an explicit diagrammatic description of the knot family~$\{J_m\}_{m=1}^\infty$;

\item[$\circ$]  We analyze the geometry of the resulting diagrams to show that the family satisfies conditions~(1) and~(2) of the reformulation of Theorem~\ref{th:HU}; 

\item[$\circ$] We combine Lemma~\ref{lem:torus-meridian} with successive applications of Lemma~\ref{lem:tomsk} to prove that the family is infinite.
\end{itemize}

\medskip
\begin{proof}[Proof of Theorem~\ref{th:HU}] 
By Lemma~\ref{lem:spec-diag}, the knot $K_0$ admits a special diagram locally structured as shown in Fig.~\ref{ris:spec-diag} and such that changing the crossing labeled $\boxed{c_i}$ in this diagram yields a diagram of $K_i$ for each $i\in \{1,2,\dots, n\}$. Relying on the local geometric structure of the special diagram of $K_0$, we provide an explicit diagrammatic description of the knot family $\{J_m\}_{m=1}^\infty$. The construction is inductive: the diagram of $J_1$ is obtained from the diagram of an auxiliary knot $J_0$, and, for each $m \ge 2$, the diagram of $J_m$ is obtained from the diagram of $J_{m-1}$. The knot $J_0$ serves only as an intermediate technical device and is not a member of the family $\{J_m\}_{m=1}^\infty$.

We begin by giving  an explicit diagrammatic description of the knot $J_0$. The relevant part of the diagram of $J_0$ is shown in Fig.~\ref{ris:j-0}. Outside the indicated region, the diagram of $J_0$ agrees with the original special diagram of $K_0$.

We next use the diagram of $J_0$ to construct the diagram of $J_1$. To this end, we introduce an auxiliary $2$-tangle~$P_1^2$, constructed as follows. 

According to Schubert's theorem~\cite[Satz 6]{Schubert1954}, the set~$\mathrm{C}(Q)$ of all companions of an arbitrary knot $Q$ is finite. Let $P_1$ be an arbitrary prime knot not contained in the finite set $\bigcup_{i=0}^{n} \mathrm{C}(K_i)$. Starting with a $1$-tangle whose arc is knotted like $P_1$, we double its strand by shifting it along an arbitrarily chosen continuous normal vector field (see Fig.~\ref{ris:knot-to-2-t}). We denote the resulting $2$-tangle by $P_1^2$.

\begin{figure}[p]
\center{\includegraphics[width=1\linewidth]{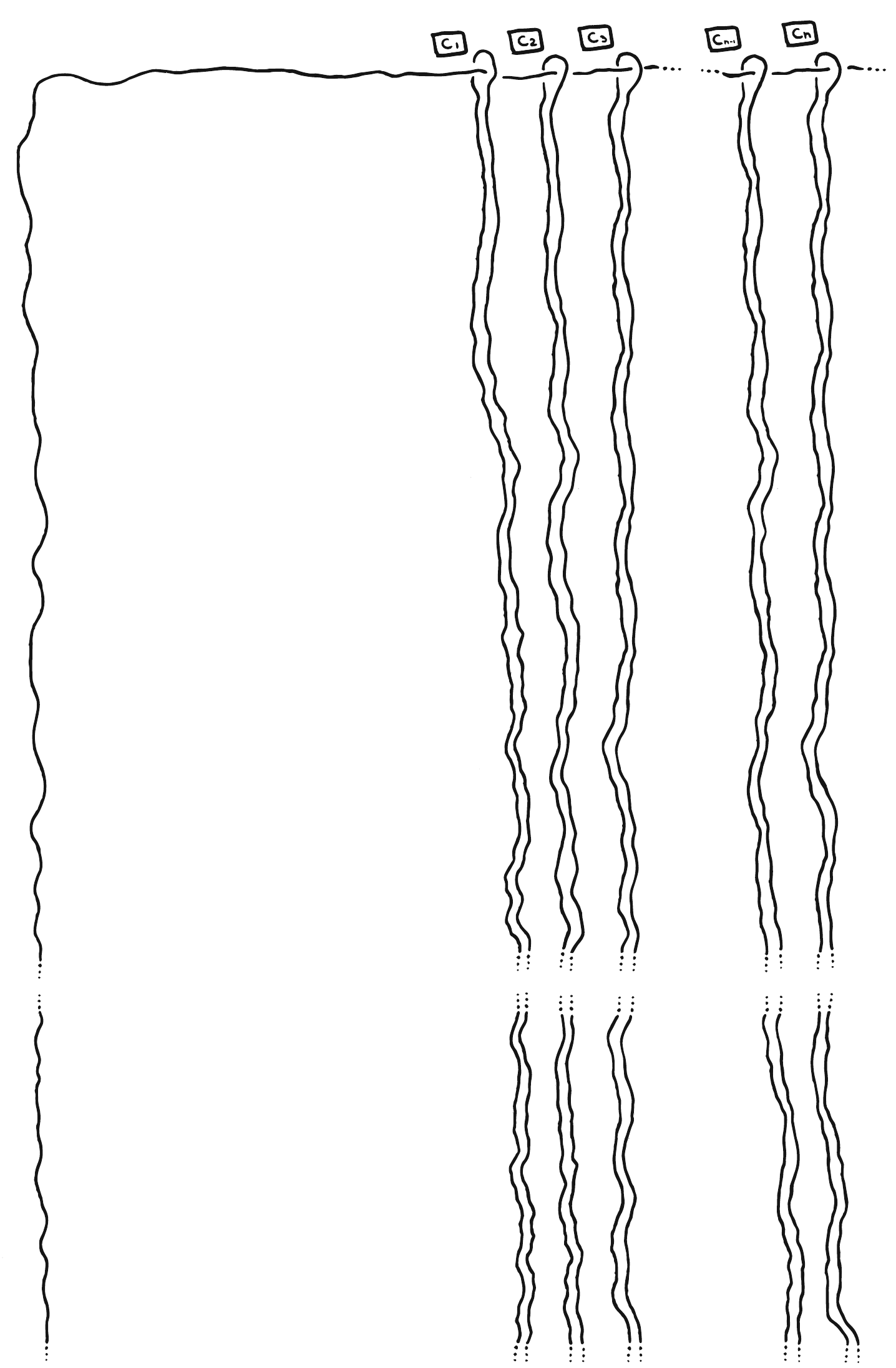}}
\caption{The relevant part of the special diagram of $K_0$.}
\label{ris:spec-diag}
\end{figure}

\begin{figure}[p]
\center{\includegraphics[width=1\linewidth]{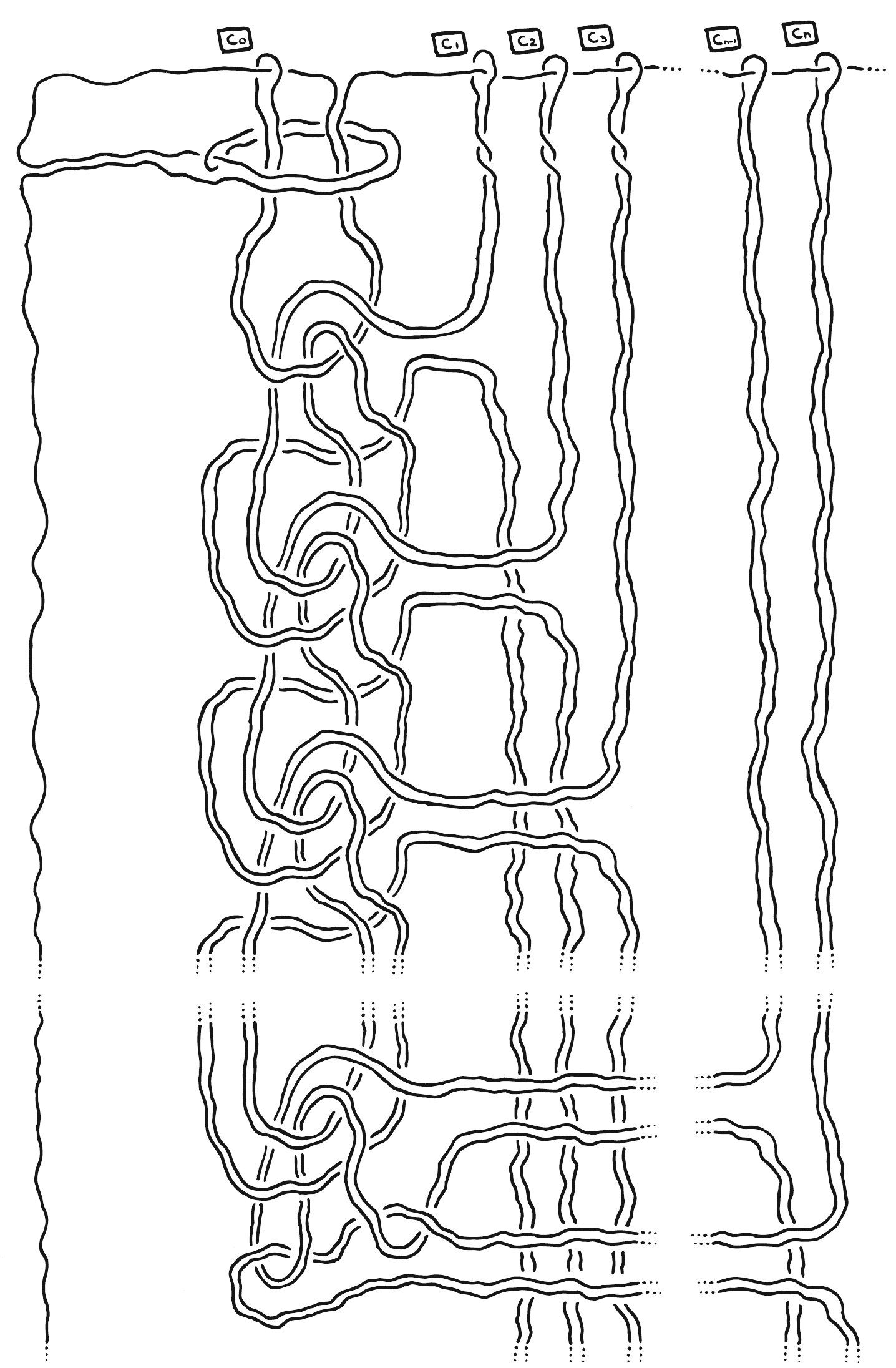}}
\caption{The relevant part of the diagram of $J_0$.
}
\label{ris:j-0}
\end{figure}

We are now in a position to give an explicit diagrammatic description of the knot~$J_1$.
The relevant part of the diagram of $J_1$ is shown in Fig.~\ref{ris:j-1}. 
This diagram includes the diagram of the previously constructed $2$-tangle $P_1^2$ in a compatible fashion (see Fig.~\ref{ris:tie-a-loop-4}, right) and also contains a crossing labeled $\boxed{1}$. Outside the indicated region, the diagram of $J_1$ agrees with the original special diagram of $K_0$.

\begin{figure}[H]
\center{\includegraphics[width=0.8\linewidth]{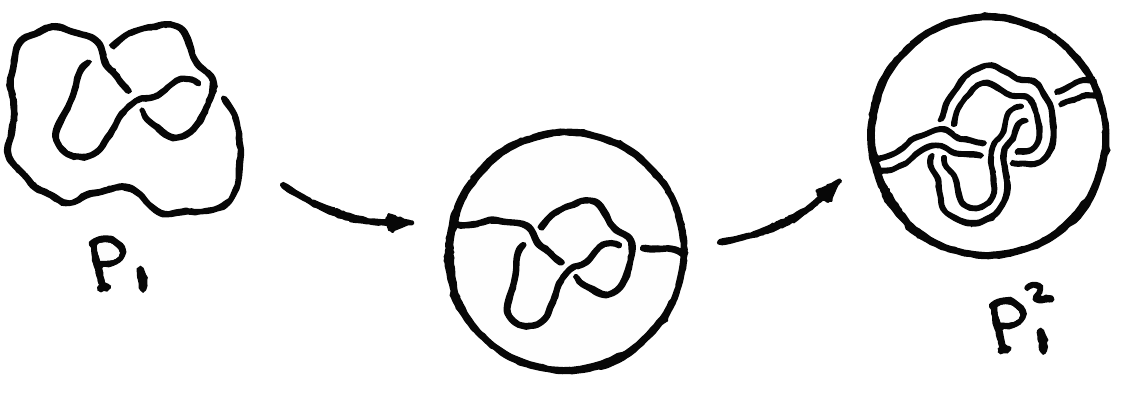}}
\caption{ The auxiliary tangle $P_1^2$ derived from the knot $P_1$.
}
\label{ris:knot-to-2-t}
\end{figure}

More geometrically, the knot $J_1$ arises from $J_0$ through the operation illustrated in Fig.~\ref{ris:tie-a-loop-4}. We take the strand of the knot $J_0$ in the lower left part of the diagram in Fig.~\ref{ris:tie-a-loop-4}, form a small elongated loop out of it, and tie this loop into the knot $P_1$. Next, we wrap the loop around the pair of strands in the upper part of the diagram of $J_0$ and change the crossing labeled $\boxed{1}$, as if fastening a clasp.

\begin{figure}[H]
\center{\includegraphics[width=0.9\linewidth]{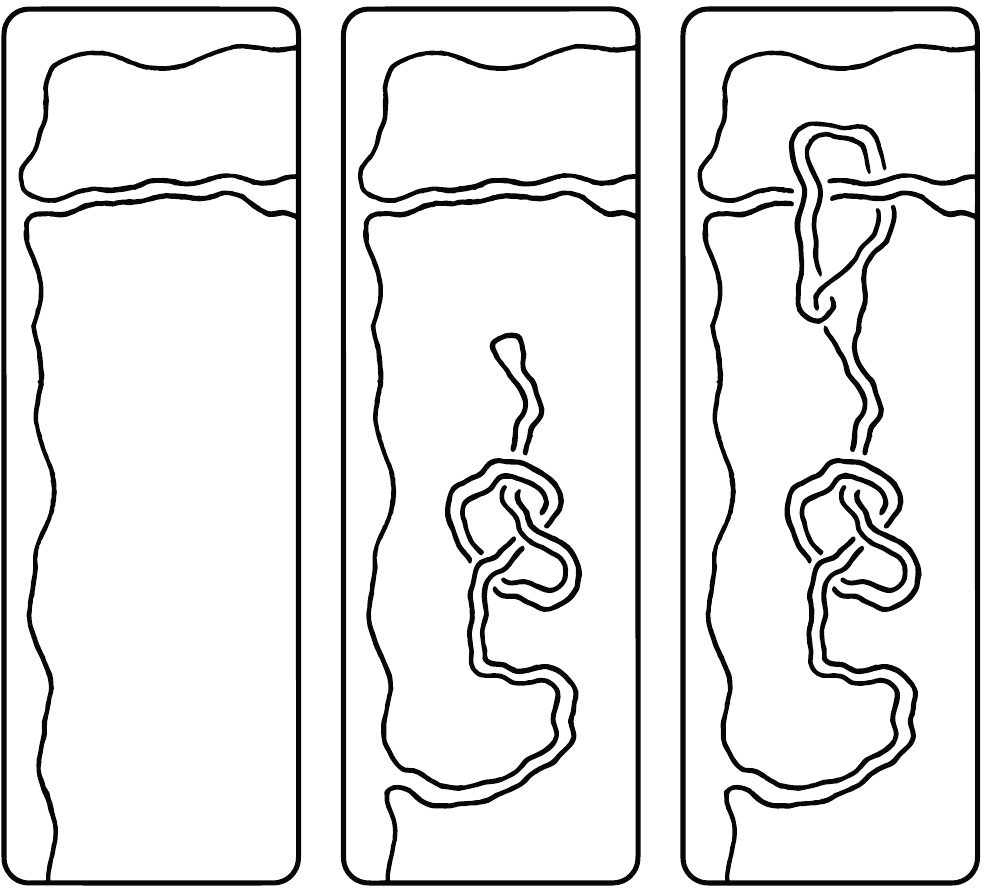}}
\caption{Tying a loop and fastening the clasp.}
\label{ris:tie-a-loop-4}
\end{figure}

\begin{figure}[p]
\center{\includegraphics[width=1\linewidth]{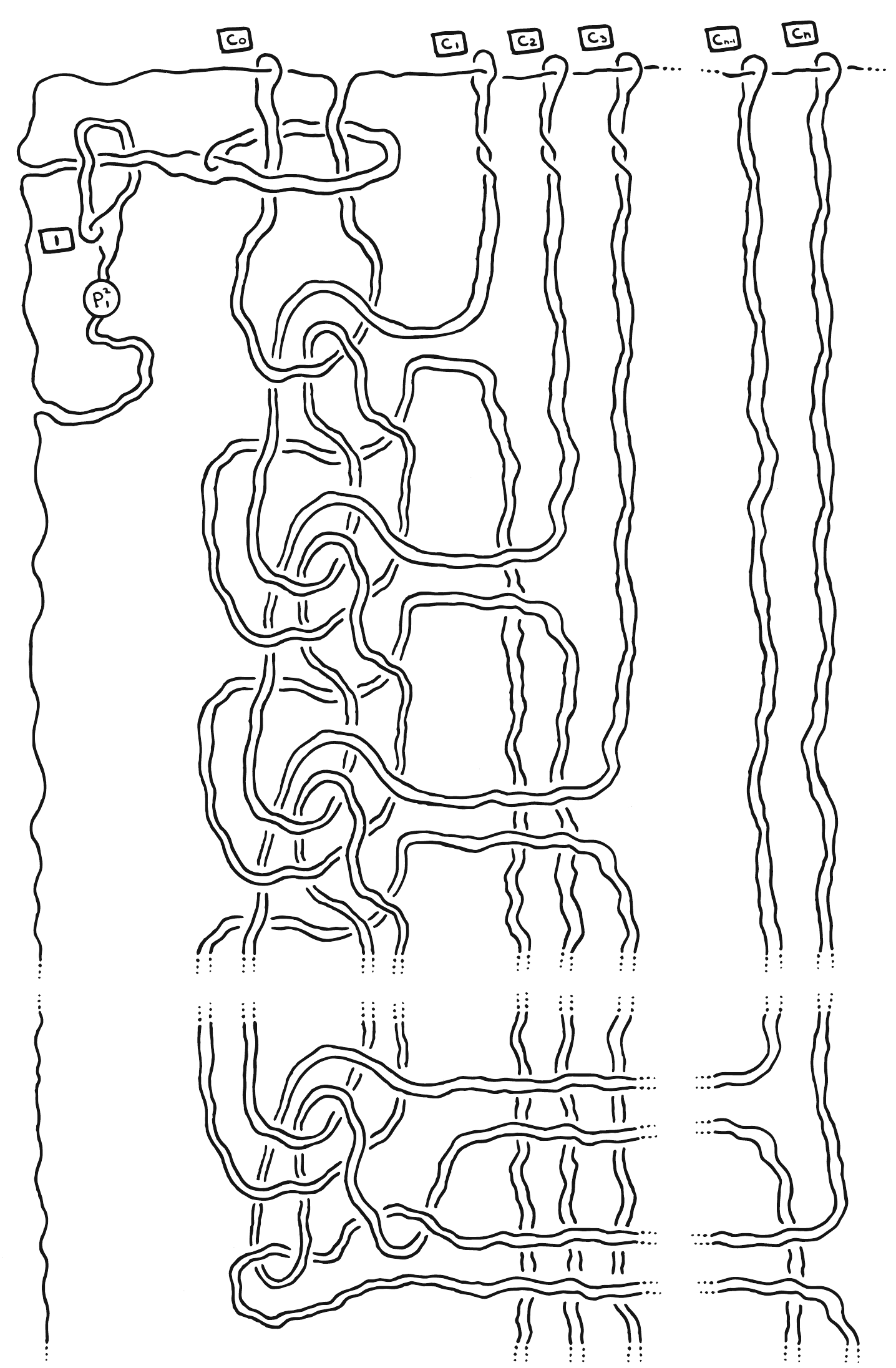}}
\caption{The relevant part of the diagram of $J_1$.}
\label{ris:j-1}
\end{figure}

\begin{figure}[p]
\center{\includegraphics[width=1\linewidth]{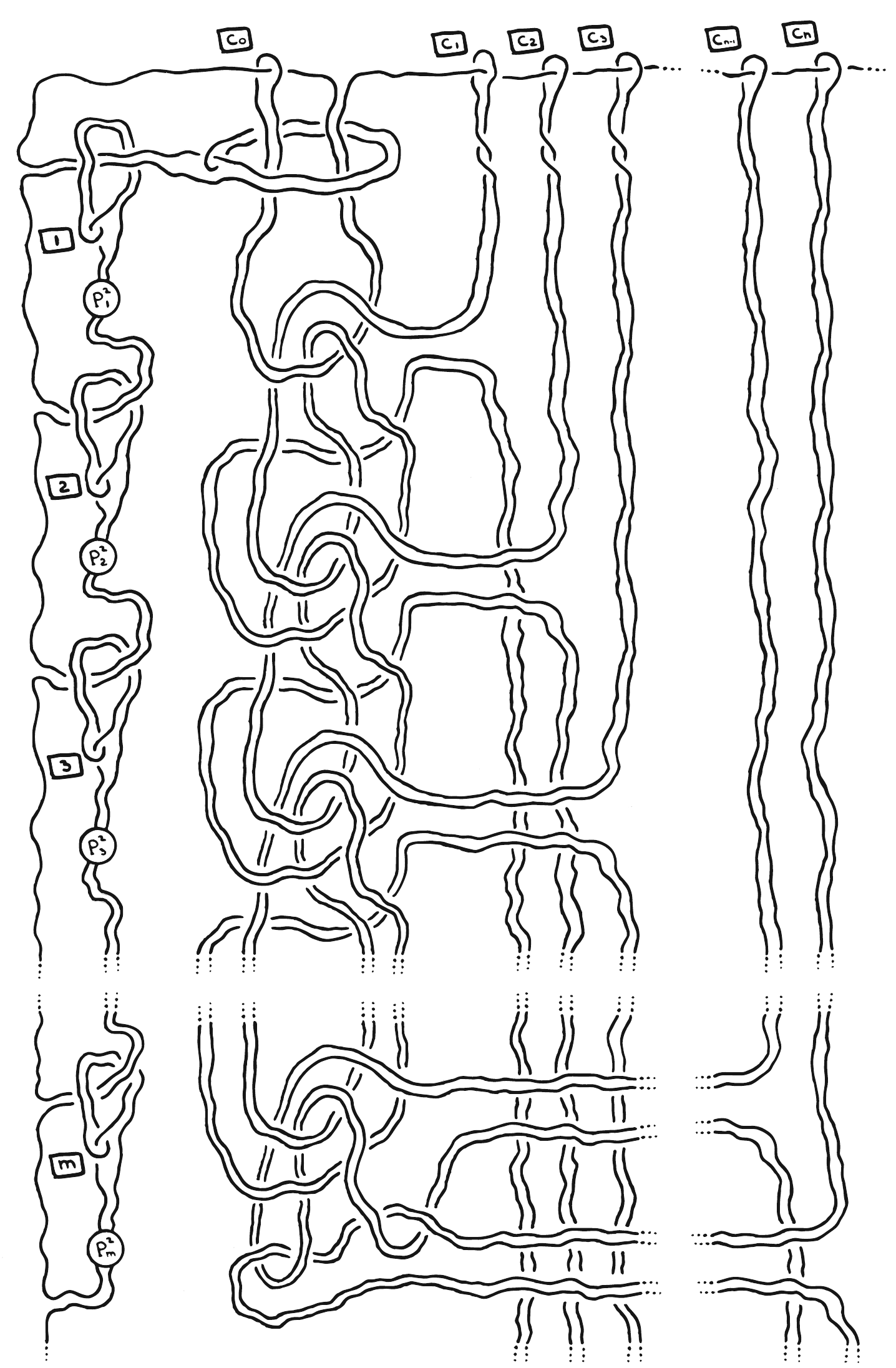}}
\caption{The relevant part of the diagram of $J_m$.}
\label{ris:j-m}
\end{figure}

We are now in a position to give an explicit diagrammatic description of the knot~$J_m$ for $m \ge 2$. With the knots $J_1, J_2,\dots, J_{m-1}$ obtained in the preceding steps, we let $P_m$ be an arbitrary prime knot not contained in the finite set$$\bigcup_{i=0}^{n} \mathrm{C}(K_i) \cup \bigcup_{k=1}^{m-1} \mathrm{C}(J_k).$$ In the same way that the $2$-tangle $P_1^2$ was derived from the knot $P_1$, we derive the~$2$-tangle $P_m^2$ from the knot $P_m$.  The relevant part of the diagram of $J_m$ is shown in Fig.~\ref{ris:j-m}. This diagram includes the diagram of the previously constructed~$2$-tangles $P_1^2, P_2^2,\dots, P_m^2$ in a compatible fashion and also contains crossings labeled~$\boxed{1}, \,\boxed{2},\,\dots ,\,\boxed{m}$.
Outside the indicated region, the diagram of $J_m$ agrees with the original special diagram of $K_0$.

Analogously, the knot $J_m$ can be seen as arising from $J_{m-1}$ through the operation illustrated in Fig.~\ref{ris:tie-a-loop-4}. 
The difference is that the corresponding loop should be wrapped around the loop from the previous stage yielding $J_{m-1}$, instead of the upper pair of strands (see Fig.~\ref{ris:j-m} and Fig.~\ref{ris:tie-a-loop-4}).

Observe that for any $i \neq k$ with $i, k \ge 1$, the knot $J_i$ differs from $J_k$ by a single crossing change. Indeed, if we assume $i>k$ without loss of generality, changing the crossing labeled $\boxed{k+1}$ turns the diagram of $J_i$ into a diagram of $J_k$. Moreover, as shown in Fig.~\ref{ris:j-m}, changing the crossing labeled $\boxed{c_j}$ turns the diagram of $J_m$ into a diagram of $K_j$ for every $j\in\{0,1,\dots,n\}$ and $m\ge 1$.

\begin{figure}[H]
\center{\includegraphics[width=0.55\linewidth]{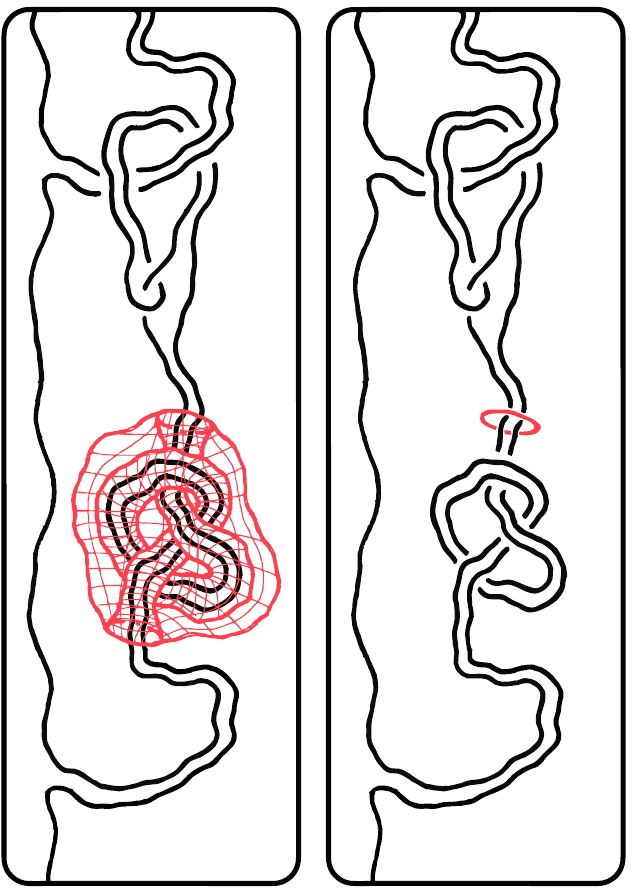}}
\caption{The red knotted torus is incompressible in $S^3\setminus \operatorname{Int}\big(N(J_m)\big)$ if and only if the red meridian curve is linked to  $J_m$.}
\label{ris:torus-meridian}
\end{figure}

\begin{figure}[p]
\center{\includegraphics[width=0.95\linewidth]{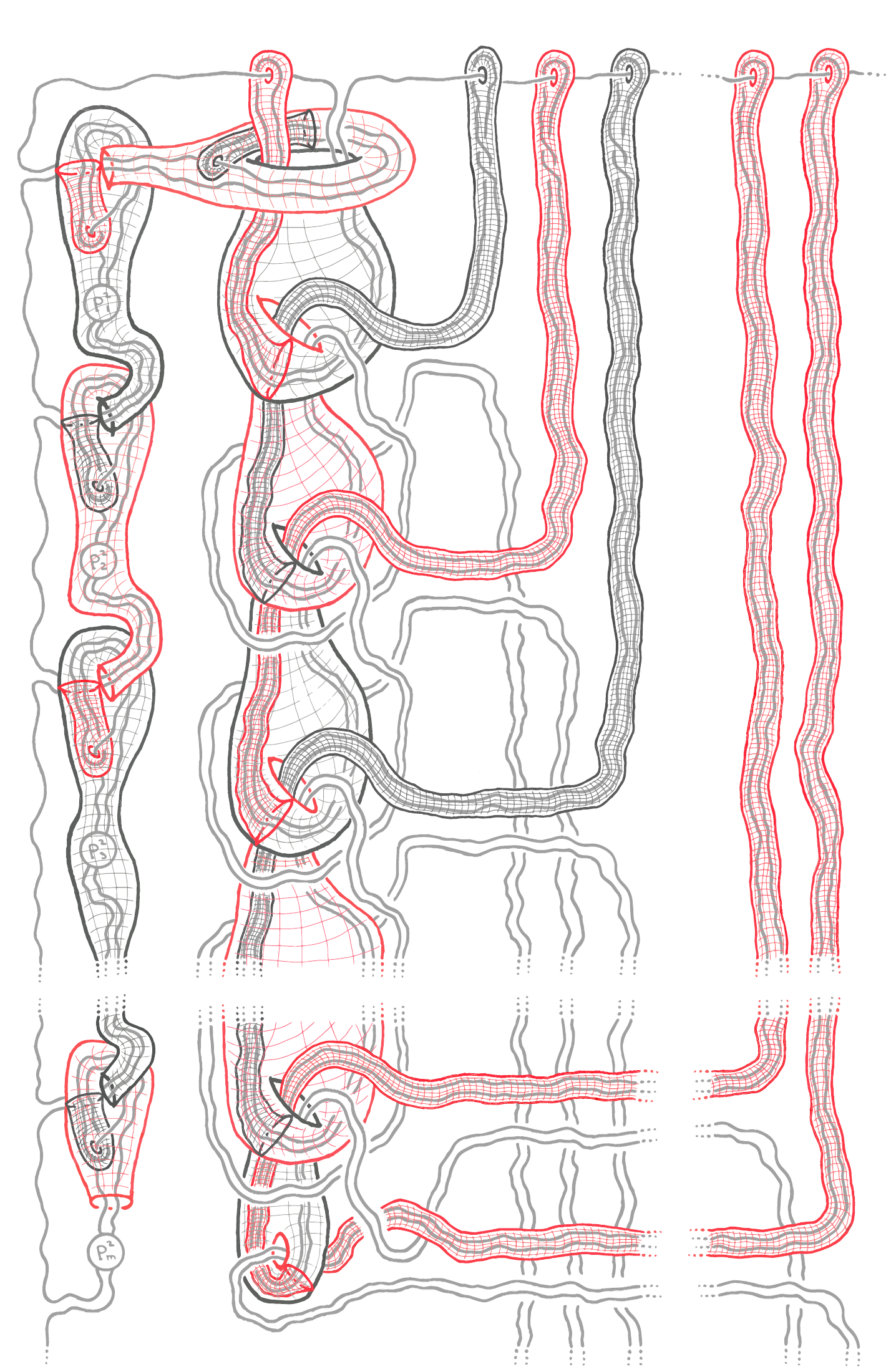}}
\caption{The depicted grope confirms that the red meridian curve is linked to $J_m$.}
\label{ris:steps}
\end{figure}

Next, we prove that the knots $J_m$, $J_k$, and $K_i$ are pairwise non-isotopic for every~$m, k \ge 1$ with $m \neq k$ and every $i \in \{0, 1, \dots, n\}$. We may assume without loss of generality that $k<m$. By construction, for every $m\ge 1$, there exists a solid torus~$W\subset S^3$ knotted like  $P_m$ and containing $J_m$ (see Fig.~\ref{ris:torus-meridian}, left). Note that the boundary torus $\partial W$ of this solid torus is not boundary-parallel in~\mbox{$S^3\setminus \operatorname{Int}\big(N(J_m)\big)$}, where $N(J_m)$ denotes the closed tubular neighborhood of $J_m$. Indeed, if this torus is boundary-parallel in the given manifold, then any meridian curve on it must have linking number $\pm 1$ with $J_m$ (after equipping the curves with arbitrary orientations). However, as shown in Fig.~\ref{ris:torus-meridian}, each meridian curve of $\partial W$ has zero linking number with~$J_m$. By Remark~\ref{rem:inco-companion},  if $\partial W$ is incompressible in $S^3\setminus \operatorname{Int}\big(N(J_m)\big)$, then~$P_m$ is a companion of~$J_m$. 
Since $P_m$ is not a companion of any~$J_k$ with $k<m$ or any~$K_i$ with~$i \in \{0,1,\dots,n\}$, it remains to show that $\partial W$ is incompressible in~\mbox{$S^3\setminus \operatorname{Int}\big(N(J_m)\big)$}.

The incompressibility of $\partial W$ in $S^3\setminus \operatorname{Int}\big(N(J_m)\big)$ is implied by the incompressibility of $\partial W$ in $S^3\setminus J_m$. By Lemma~\ref{lem:torus-meridian}, the torus $\partial W$ is incompressible in $S^3\setminus J_m$ if and only if a meridian curve of the solid torus $W$ is linked to $J_m$. To show that a meridian curve of $W$ is linked to $J_m$, we apply Lemma~\ref{lem:tomsk} iteratively. We begin by constructing an unknotted one-holed torus $H \subset S^3\setminus J_m$ whose boundary $\partial H$ coincides with a meridian curve of $W$. By Lemma~\ref{lem:tomsk},  it suffices to show that each curve in a meridian-longitude pair of $H$ is linked to $J_m$. Next, for each of these two curves, we construct an unknotted one-holed torus in $S^3\setminus J_m$ and proceed recursively by applying the same reduction. The process terminates after finitely many steps, when the linking of the relevant curves with $J_m$ can be verified directly via linking numbers. As shown in Fig.~\ref{ris:steps}, the process terminates after constructing\footnote{For a more detailed, step-by-step illustration of the construction of the resulting grope, see the Supplementary Material at \url{https://odisub.github.io/\#grope}.} at most~$2m+2n+3$ one-holed tori. The resulting grope confirms that a meridian curve of $W$ is linked to $J_m$, as required. This completes the proof.

\end{proof}

\newpage
\section{The Goussarov--Habiro Clasper Perspective}\label{sec:GH}

In this section, we explain the origin of the diagrammatic description for the family of knots $\{J_m\}_{m=1}^\infty$ introduced in the proof of Theorem~\ref{th:HU}. Indeed, the proof relies crucially on the diagrammatic pattern illustrated in Fig.~\ref{ris:j-0} and the subsequent figures. The Brunnian nature of this pattern allows us to relate the knot $J_m$ to the knots~$K_0, K_1, \dots, K_n$. In what follows, we use Goussarov--Habiro clasper theory to reconstruct the underlying construction strategy and describe how the pattern is built step by step.

\begin{figure}[H]
\center{\includegraphics[width=0.82\linewidth]{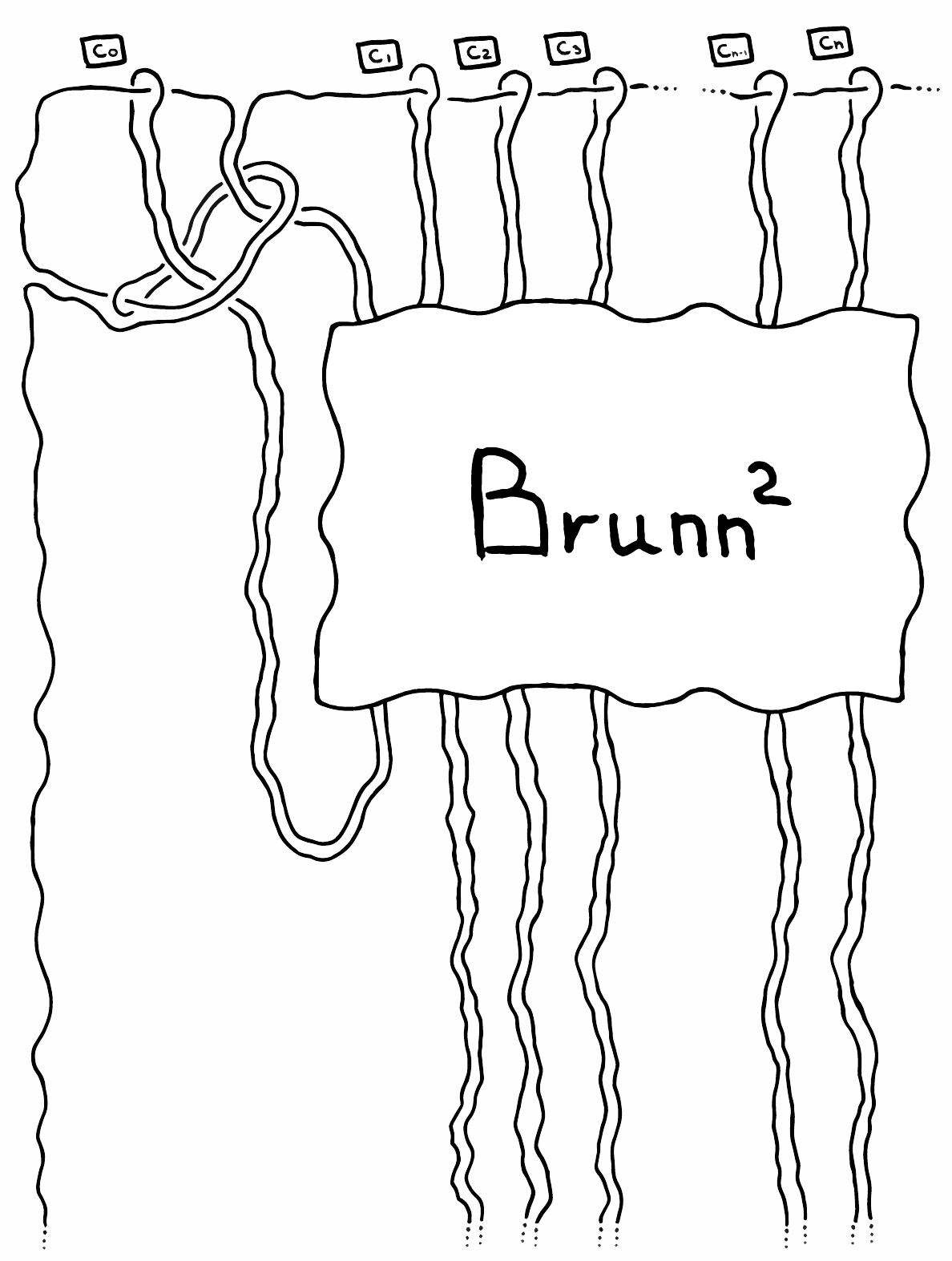}}
\caption{The template used to construct the knot $J_0$, where pairs of strands form a ``doubled'' Brunnian braid on $n+1$ strands.}
\label{ris:brunn}
\end{figure}

The structure of the special diagram of $K_0$, partially shown in Fig.~\ref{ris:spec-diag},  suggests how the diagram of $J_0$ should be constructed. A fragment of the corresponding template for the diagram of $J_0$ is shown in Fig.~\ref{ris:brunn}. The sector labeled $\boxed{\mathrm{Brunn}^2}$ in Fig.~\ref{ris:brunn} is to be filled with a ``doubled'' Brunnian braid on $n+1$ strands. Note that changing the crossing labeled~$\boxed{c_i}$ in the template diagram yields a diagram of $K_i$.

However, the methods used in the proof of Theorem~\ref{th:HU} impose certain constraints on both the choice of the doubled Brunnian braid and its placement within the sector.
For example, inserting a ``doubled'' Brunnian braid in its standard diagrammatic representation into the sector labeled $\boxed{\mathrm{Brunn}^2}$ would make it far from clear how to identify the grope we aim to construct in the final stage of the proof of Theorem~\ref{th:HU}.

We use Goussarov--Habiro clasper techniques to explain how we arrived at the specific Brunnian pattern used to fill the sector in the proof of Theorem~\ref{th:HU}. We use the standard graphical notation for claspers and Dehn surgery on framed links (see, e.g.,~\cite{Habiro2000}). 

\begin{figure}[H]
\center{\includegraphics[width=0.81\linewidth]{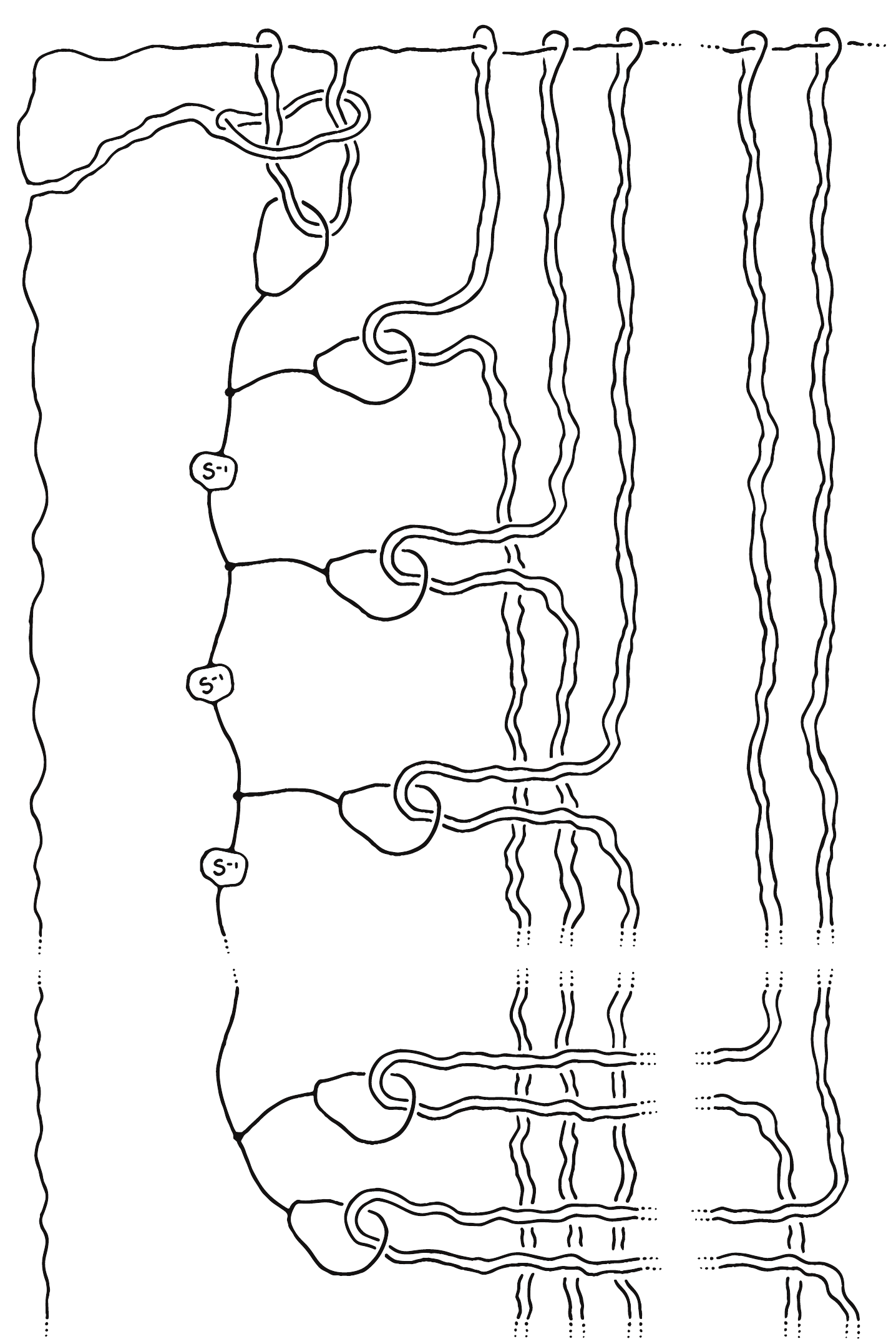}}
\caption{A clasper in the complement of $K_0$.}
\label{ris:clasper}
\end{figure}

We begin by isotoping the special diagram of $K_0$, shown in Fig.~\ref{ris:spec-diag}, and then construct a clasper in the complement of $K_0$, as illustrated in Fig.~\ref{ris:clasper}.

\begin{figure}[H]
\center{\includegraphics[width=1\linewidth]{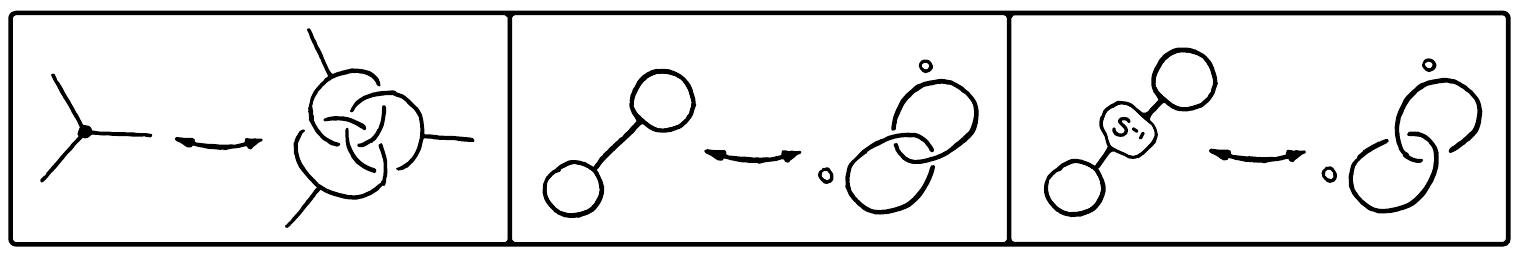}}
\caption{Decomposition into elementary claspers and construction of a surgery diagram.}
\label{ris:claspers-change}
\end{figure}

\begin{figure}[H]
\center{\includegraphics[width=1\linewidth]{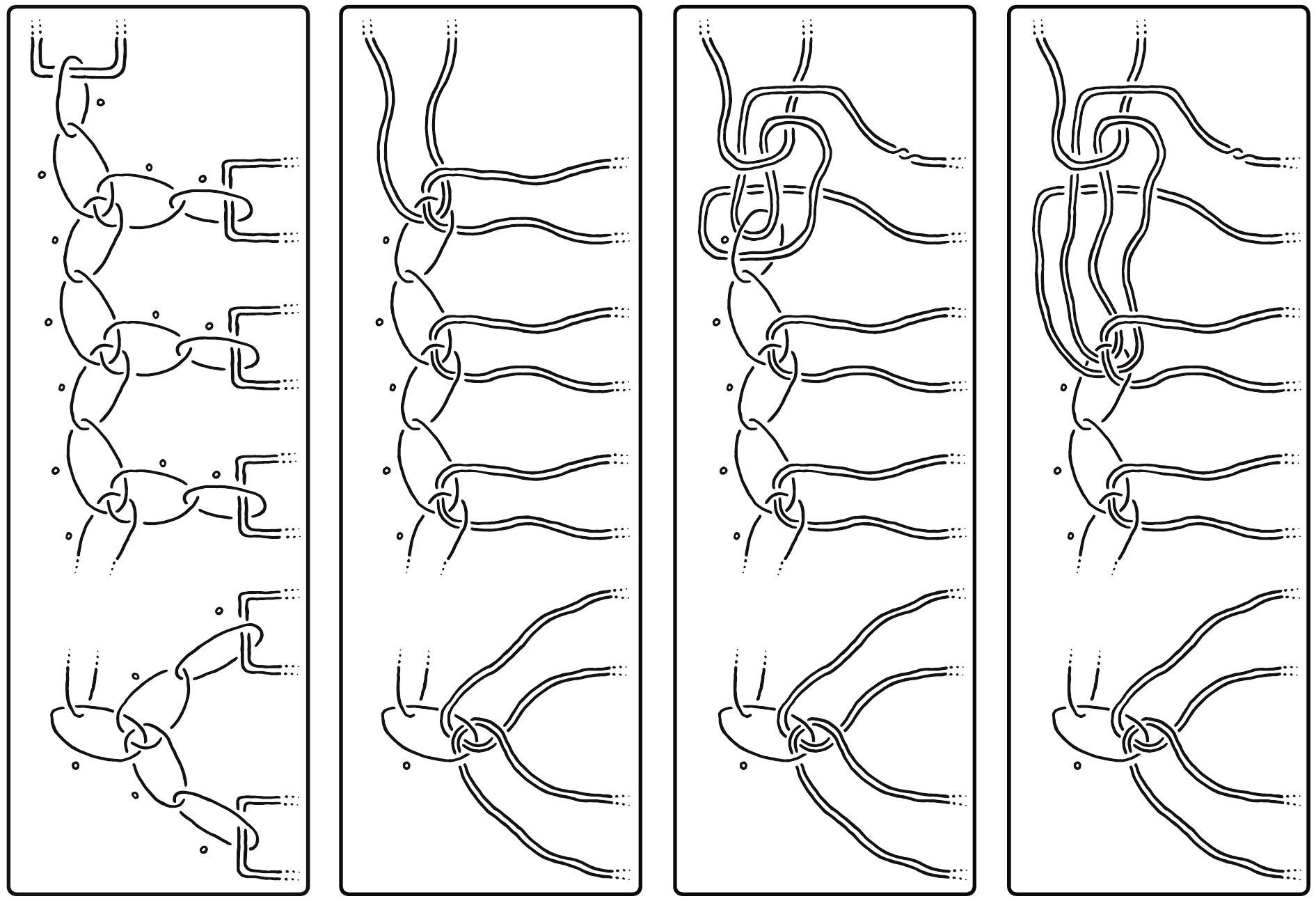}}
\caption{The surgery diagram corresponding to the constructed clasper.}
\label{ris:surgery}
\end{figure}

We then decompose the clasper into elementary claspers, as shown in Fig.~\ref{ris:claspers-change}.
 Next, we construct a framed link associated with these claspers in the complement of~$K_0$; see Fig.~\ref{ris:claspers-change} and Fig.~\ref{ris:surgery}. Note that surgery along this framed link leaves the ambient manifold unchanged.

The resulting surgery diagram allows us to explicitly construct the grope required for the proof of Theorem~\ref{th:HU} (see~\cite[Fig.~23, Theorem~$26^\prime$]{ConantTeichner2004}) and verify the Brunnian property of the pattern (see~\cite[Proposition~5.10 and Theorem~3.17]{Habiro2000}). By performing the corresponding slides successively, as illustrated in Fig.~\ref{ris:surgery}, and removing the redundant surgery components, we obtain the pattern shown in Fig.~\ref{ris:j-0}, which we use in the proof of Theorem~\ref{th:HU}.

\newpage
\section{Corollaries}\label{sec:cor}
Combining Theorem~\ref{th:HU} with a result of Hirasawa and Uchida (see~\cite[Theorem~1.3]{HU02}), we immediately obtain Corollary~\ref{cor:question}, which states that every simplex in the Gordian complex~$\mathcal{G}$ is a face of simplices of arbitrarily high dimension.
We now turn to the proof of Corollary~\ref{cor:infty}, which states that the geometric realization of the Gordian complex~$\mathcal{G}$ is an~$\mathbb{R}^\infty$-manifold.

\begin{proof}[Proof of Corollary~\ref{cor:infty}]
Combining Theorems 6.11.1 and 6.12.2 of~\cite{Sakai2020}, we obtain the following characterization. The geometric realization $\vert{}\mathcal{K}\vert{}$ of a countable simplicial complex $\mathcal{K}$ is an $\mathbb{R}^\infty$-manifold if and only if the link $\operatorname{Lk}(\sigma, \mathcal{K})$ at every simplex~$\sigma \in \mathcal{K}$ is non-empty and contractible.
Since the Gordian complex~$\mathcal{G}$ is countable and Corollary~\ref{cor:question} implies that the link at every simplex in~$\mathcal{G}$ is non-empty, it remains to show that~$\operatorname{Lk}(\sigma, \mathcal{G})$ is contractible for every simplex $\sigma \in \mathcal{G}$. For this purpose, it suffices to show that~$\operatorname{Lk}(\sigma, \mathcal{G})$ contains a cone over each of its finite subcomplexes.

Let $\sigma$ be an arbitrary simplex in~$\mathcal{G}$ with vertices $s_1, s_2, \ldots, s_m$. Note that the subgraph of the Gordian graph induced by these vertices is complete. By definition, the link $\operatorname{Lk}(\sigma, \mathcal{G})$~consists of all simplices~$\xi$ such that $\sigma \cap \xi = \varnothing$ and $\sigma \cup \xi$ is a simplex in~$\mathcal{G}$. Thus, the vertices $z_1, z_2, \dots, z_k$ of a simplex~$\xi$ span a complete subgraph of the Gordian graph, and every~$z_i$ is adjacent to every~$s_j$ for $i \in \{1, 2, \dots, k\}$ and~$j \in \{1, 2, \dots, m\}$.

Let $\tau$ be an arbitrary finite subcomplex of~$\operatorname{Lk}(\sigma, \mathcal{G})$, and let $t_1, t_2, \dots, t_l$ be its vertices. Each of these vertices is adjacent to the vertex~$s_1$ of~$\sigma$, since each belongs to a simplex in~$\operatorname{Lk}(\sigma, \mathcal{G})$.
Thus, the Gordian graph contains a star subgraph on the vertex set~$s_1, s_2, \dots, s_m, t_1, t_2, \dots, t_l$ centered at~$s_1$. By Theorem~\ref{th:HU} and~\cite[Theorem~1.3]{HU02}, there exists a vertex~$v$ in the Gordian graph that lies outside this star subgraph and is adjacent to every vertex of the star. In particular, the vertex~$v$ is adjacent to every vertex of~$\sigma$, and hence belongs to the link~$\operatorname{Lk}(\sigma, \mathcal{G})$. Moreover, since $v$ is adjacent to every vertex of~$\tau$, the join $v * \tau$ is contained in~$\operatorname{Lk}(\sigma, \mathcal{G})$ and forms the desired cone over~$\tau$.
\end{proof}

\printbibliography

\noindent {Saint Petersburg Department of Steklov Mathematical Institute, \\ 27 Fontanka, St. Petersburg, 191023, Russia}

\medskip 
\noindent \emph{Email address:} \url{alex98250@gmail.com}

\end{document}